\pdfoutput=1
\documentclass[11pt]{article}

\usepackage{amsmath,amssymb,amsthm}
\usepackage[margin=1in]{geometry}
\usepackage[pdfauthor={Zahriddin Muminov, Marks Ruziboev},pdftitle={Stability of the sharp dispersive decay for discrete Schroedinger operators on the lattice Zd, d>=3}]{hyperref}
\usepackage{enumitem}

\numberwithin{equation}{section}
\newtheoremstyle{upright}{\topsep}{\topsep}{\normalfont}{}{\bfseries}{.}{0.5em}{}
\theoremstyle{upright}
\newtheorem{theorem}{Theorem}[section]
\newtheorem{lemma}[theorem]{Lemma}
\newtheorem{proposition}[theorem]{Proposition}
\newtheorem{corollary}[theorem]{Corollary}
\newtheorem{assumption}[theorem]{Assumption}

\newtheorem{remark}[theorem]{Remark}
\newtheorem{example}[theorem]{Example}

\newcommand{\Z}{\mathbb{Z}}
\newcommand{\R}{\mathbb{R}}
\newcommand{\C}{\mathbb{C}}
\newcommand{\T}{\mathbb{T}}
\newcommand{\jap}[1]{\langle #1\rangle}
\newcommand{\oneinf}{\ell_1\to\ell_\infty}
\DeclareMathOperator{\sgn}{sgn}
\DeclareMathOperator*{\slim}{s-lim}

\title{\bfseries Stability of the sharp dispersive decay for discrete Schr\"odinger operators on the lattice $\mathbb{Z}^d$, $d\geq3$}
\author{Zahriddin Muminov$^{1,2}$ and Marks Ruziboev$^{2}$\\[6pt]
\small $^1$National Pedagogical University of Uzbekistan, Tashkent, 100185 Uzbekistan\\
\small $^2$Romanovskii Institute of Mathematics, Tashkent, 100174 Uzbekistan\\[4pt]
\small E-mail: zimuminov@gmail.com, marx.ruziboyev@gmail.com}
\date{}

\begin{document}
\maketitle

\begin{abstract}
We consider the discrete Schr\"odinger operator $H=-\Delta+V$ acting in $\ell_2(\Z^d)$, $d\geq3$, where $\Delta$ is the discrete Laplacian and $V$ is a real-valued potential. The kernel of the free evolution $e^{-itH_0}$ is a product of Bessel functions, and $\|e^{-itH_0}\|_{\oneinf}$ decays as $|t|^{-d/3}$. In the dimension $d=3$ this rate is not integrable in time, and the usual perturbative argument loses a logarithm at every order of the Dyson expansion. We prove that the obstruction disappears if the supremum over the lattice is taken after the time integration: the number $L_d=\sup_n\int_0^\infty|(e^{-itH_0})(n)|\,dt$ is finite for all $d\geq3$, and $L_3\leq B(\frac12,\frac14)^2/\pi^2\approx2.786$. Using this fact and a decomposition of the Dyson simplex according to its longest time interval, we prove that
\[
\|e^{-itH}\|_{\oneinf}\leq C\jap t^{-d/3},\qquad t\in\R,
\]
whenever $Q(V)=\sup_n\sum_mL(n-m)|V(m)|<1$. In particular, this holds if $\|V\|_{\ell_1(\Z^3)}<0.358$. We show that the decay rate is optimal for every decaying potential. We also establish uniform $\ell_1\to\ell_\infty$ resolvent estimates up to and including the thresholds, the unitarity of the wave operators and an absolutely convergent Born series for their kernels. Finally, we show that no estimate of this type holds in the dimensions $d=1,2$.
\end{abstract}


\section*{Introduction}

Dispersive estimates of the form
\[
\|e^{-itH}P_{ac}(H)\|_{L_1\to L_\infty}\leq C|t|^{-\sigma},\qquad t\ne0,
\]
are a basic tool in the study of the long-time behaviour of quantum systems. By the abstract theorem of Keel and Tao \cite{KeelTao} they imply Strichartz estimates, and they play a crucial role in the analysis of the asymptotic stability of solitary waves and of the scattering of small solutions of nonlinear equations.

For the continuous Schr\"odinger operator $-\Delta+V$ in $\R^3$ the dispersive estimate with the free rate $|t|^{-3/2}$ was established by Journ\'e, Soffer and Sogge \cite{JSS}. It was later obtained under much weaker conditions on $V$ by Rodnianski and Schlag \cite{RodnianskiSchlag} and by Goldberg and Schlag \cite{GoldbergSchlag}. In particular, the estimate holds for potentials whose global Kato and Rollnik norms are small \cite{RodnianskiSchlag}.

In recent years discrete Schr\"odinger operators on lattices have received considerable attention, both as models of solid state physics and as approximations of continuous systems \cite{ALMM,BoutetSahbani,IsozakiKorotyaev}. Their spectral theory shows remarkable differences from the continuous case. In particular, the spectrum of the free operator $H_0=-\Delta$ on $\Z^d$ contains, besides its bottom and its top, interior thresholds, which are the critical values of the dispersion relation. Threshold phenomena, such as virtual levels (threshold resonances) and threshold eigenvalues, were studied for two-particle lattice Hamiltonians and Friedrichs models in \cite{ALMM,ALM07}, and for lattice Schr\"odinger operators with point and non-local potentials in \cite{HMK,MAL20}. In three-particle lattice systems, threshold resonances of the two-particle subsystems lead to the Efimov effect \cite{ALM04}. Scattering theory for discrete Schr\"odinger operators with short-range potentials was developed in \cite{BoutetSahbani,IsozakiKorotyaev,BellissardSchulzBaldes}.

For the free discrete Schr\"odinger equation, Stefanov and Kevrekidis \cite{StefanovKevrekidis} proved that $\|e^{-itH_0}\|_{\oneinf}$ decays as $|t|^{-d/3}$, which is slower than the decay $|t|^{-d/2}$ in the continuous case. The reason is that the kernel of $e^{-itH_0}$ is a product of Bessel functions $J_n(t)$, which behave like the Airy function near the turning point $n\approx t$.

In the one-dimensional case the dispersive estimate $\|e^{-itH}P_c(H)\|_{\oneinf}=O(|t|^{-1/3})$ for decaying potentials was obtained by Pelinovsky and Stefanov \cite{PelinovskyStefanov}, Cuccagna and Tarulli \cite{CuccagnaTarulli} and Egorova, Kopylova and Teschl \cite{EKT}, and the $\ell_p$-continuity of the wave operators was proved by Cuccagna \cite{Cuccagna}. In the dimensions $d=2,3$ the long-time asymptotics of $e^{-itH}$ in weighted $\ell_2$ spaces were found by Komech, Kopylova and Vainberg \cite{KKV} and by Kopylova \cite{Kopylova3D} for finitely supported potentials satisfying a non-singularity condition at the thresholds.

The closest work to the present paper is that of Korotyaev and M\o ller \cite{KM}. They obtained weighted estimates for $e^{it\Delta}$ and for the free resolvent in terms of integrals of Bessel functions, and applied them to discrete Schr\"odinger operators in the dimensions $d\geq3$ with potentials from $\ell_p(\Z^d)$. In particular, they proved that the wave operators exist and are complete, and that for small potentials the point and the singular continuous spectra are absent. Uniform bounds of discrete Birman--Schwinger operators, and as an application the unitary equivalence of $H_0$ and weakly coupled operators $H$, were obtained by Tadano and Taira \cite{TadanoTaira}. Uniform resolvent estimates in the dimension three are due to Taira \cite{Taira}. However, as far as we know, time-decay estimates in the unweighted norm $\|\cdot\|_{\oneinf}$ for the perturbed evolution $e^{-itH}$ with decaying potentials on $\Z^d$, $d\geq2$, have not been obtained so far.

The dimension $d=3$ is critical. The free decay $|t|^{-1}$ is not integrable at infinity, and the standard perturbative argument, which estimates each factor of the Dyson expansion by $\kappa(t)=\|e^{-itH_0}\|_{\oneinf}$, produces a factor $\log t$ at every order. Note that this difficulty does not occur in $\R^3$, where the free rate $|t|^{-3/2}$ is integrable at infinity.

In this paper, we investigate the discrete Schr\"odinger operator $H=-\Delta+V$ on $\Z^d$, $d\geq3$. The main observation is the following. Although $\int_0^\infty\kappa(t)\,dt=\infty$ for $d=3$, the number
\[
L_d=\sup_{x\in\Z^d}\int_0^\infty|K_t(x)|\,dt,
\]
where $K_t(x)$ is the kernel of $e^{-itH_0}$, is finite for all $d\geq3$: the supremum over the lattice is taken after the time integration. We give an explicit bound for $L_d$ by means of the Hausdorff--Young inequality. Combining this with a decomposition of the Dyson simplex according to its longest time interval, we obtain the following results under the natural condition $Q(V)<1$, where $Q(V)$, defined in (\ref{eq:Qdef}), is a lattice analogue of the global Kato norm:
\begin{itemize}
\item the sharp dispersive estimate $\|e^{-itH}\|_{\oneinf}\leq C\jap t^{-d/3}$ (theorem~\ref{thm:main}), with explicit sufficient conditions on $V$ in $\ell_1(\Z^d)$ and in $\ell_p(\Z^d)$ (corollary~\ref{cor:conditions});
\item the optimality of the decay rate for every decaying potential (theorem~\ref{thm:sharp});
\item uniform resolvent estimates up to and including the thresholds, the unitarity of the wave operators, and an explicit, absolutely convergent Born series for their kernels (theorem~\ref{thm:scatt});
\item the failure of such estimates in the dimensions $d=1,2$, where arbitrarily small potentials create bound states (proposition~\ref{prop:lowdim}).
\end{itemize}
The spectral consequences in theorem~\ref{thm:scatt} are close to the results of \cite{KM,TadanoTaira}; we include them because they follow from the same estimates in a few lines and with explicit constants.

Throughout this paper we adopt the following conventions. Let $\Z^d$ be the $d$-dimensional lattice and $\T^d$ be the $d$-dimensional torus, the cube $(-\pi,\pi]^d$ with appropriately identified sides. Let $\C$ be the field of complex numbers. Denote by $\ell_p(\Z^d)$, $1\leq p\leq\infty$, the Banach space of sequences $f\colon\Z^d\to\C$ with the norm $\|f\|_{\ell_p}=(\sum_n|f(n)|^p)^{1/p}$ (with the usual modification for $p=\infty$), and by $\|T\|_{\ell_p\to\ell_q}$ the norm of an operator $T\colon\ell_p(\Z^d)\to\ell_q(\Z^d)$. The inner product in $\ell_2(\Z^d)$ is $(f,g)=\sum_nf(n)\overline{g(n)}$, and $\delta_m$ denotes the Kronecker sequence, $\delta_m(n)=1$ for $n=m$ and $\delta_m(n)=0$ otherwise. The kernel of an operator $T$ is $T(n,m)=(T\delta_m,\delta_n)$. We set $\jap x=(1+|x|^2)^{1/2}$; note that $\max(1,|x|)\leq\jap x\leq\sqrt2\max(1,|x|)$. By $J_a$ we denote the Bessel function of the first kind of order $a$, and by $B(\cdot,\cdot)$ the Beta function.

The plan of this work is as follows. In section~1 we introduce the operators and give the estimates for the free propagator. In section~2 we formulate the main results of this paper. Section~3 is devoted to the proof of the dispersive estimate and of the Strichartz estimates, and section~4 to the optimality of the decay rate. The resolvent estimates and the absolute continuity of the spectrum are proved in section~5, and the results on the wave operators in section~6. In section~7 we consider the dimensions $d=1,2$, and section~8 contains concluding remarks. Some technical materials are collected in appendices~A and~B.

\section{The free propagator}

\subsection{Description of the operators}
Let us consider the bounded self-adjoint operator $H$ acting in the Hilbert space $\ell_2(\Z^d)$ by
\begin{equation}\label{eq:H}
H=H_0+V,\qquad (H_0f)(n)=\frac12\sum_{|e|=1}\big(f(n)-f(n+e)\big),\qquad (Vf)(n)=V(n)f(n),
\end{equation}
where $V\colon\Z^d\to\R$ is a bounded function. Under the Fourier transform $\ell_2(\Z^d)\to L_2(\T^d)$ the operator $H_0$ becomes the multiplication operator by the function
\[
\omega(\theta)=\sum_{j=1}^d(1-\cos\theta_j),\qquad \theta\in\T^d.
\]
With this normalization the dispersion relation of each coordinate is $1-\cos\theta_j$, as is usual for lattice Hamiltonians. Hence $\sigma(H_0)=\sigma_{ac}(H_0)=[0,2d]$. The critical values of $\omega$, which we call the thresholds, are the numbers $\mathcal T_d=\{0,2,4,\dots,2d\}$.

By the Jacobi--Anger expansion $e^{iz\cos\theta}=\sum_{m\in\Z}i^mJ_m(z)e^{im\theta}$ and the equality $J_{-m}=(-1)^mJ_m$, the kernel of the free evolution is of convolution type, $e^{-itH_0}(n,m)=K_t(n-m)$, where
\begin{equation}\label{eq:kernel}
K_t(x)=\frac{1}{(2\pi)^d}\int_{\T^d}e^{ix\cdot\theta}e^{-it\omega(\theta)}\,d\theta
=e^{-idt}\prod_{j=1}^d i^{|x_j|}J_{|x_j|}(t),\qquad x\in\Z^d.
\end{equation}
In particular $|K_t(x)|\leq1$ and $|K_{-t}(x)|=|K_t(x)|=|K_t(-x)|$. Since $e^{-itH_0}$ is a convolution operator, we have
\[
\|e^{-itH_0}\|_{\oneinf}=\sup_{x\in\Z^d}|K_t(x)|=:\kappa(t).
\]

\subsection{Uniform decay of the kernel}
We need the following inequalities of Landau \cite{Landau}: for any integer $a\geq0$ and $x>0$
\begin{equation}\label{eq:landau}
|J_a(x)|\leq1,\qquad |J_a(x)|\leq c_L\,x^{-1/3},\qquad c_L=0.785746\ldots
\end{equation}

\begin{lemma}\label{lem:free}
For all $t\in\R$ the inequality $\kappa(t)\leq A_d\jap t^{-d/3}$ holds, where $A_d=2^{d/6}$.
\end{lemma}

\begin{proof}
By (\ref{eq:kernel}) and (\ref{eq:landau}) we have $\kappa(t)\leq\min(1,c_L^d|t|^{-d/3})$. If $|t|\leq1$, then $\jap t\leq\sqrt2$ and hence $1\leq2^{d/6}\jap t^{-d/3}$. If $|t|\geq1$, then $\jap t\leq\sqrt2|t|$, so that $|t|^{-d/3}\leq2^{d/6}\jap t^{-d/3}$, and $c_L^d<1$.
\end{proof}

\subsection{Uniform time integrability of the kernel}
For $x\in\Z^d$ we set
\begin{equation}\label{eq:Ldef}
L(x)=\int_0^\infty|K_\tau(x)|\,d\tau=\int_0^\infty\prod_{j=1}^d|J_{|x_j|}(\tau)|\,d\tau\in[0,\infty],\qquad L_d=\sup_{x\in\Z^d}L(x).
\end{equation}
Since $|J_{-a}|=|J_a|$, we have $L(x)=L(-x)$. For $p>2$ we put
\begin{equation}\label{eq:Cp}
\mathsf C_p=\frac{1}{\pi^{p-1}}\,B\Big(\frac12,\frac{p-2}{2(p-1)}\Big)^{p-1},
\end{equation}
where $B(\cdot,\cdot)$ is the Beta function. Numerically, $\mathsf C_3\approx2.7864$, $\mathsf C_4\approx2.4006$, $\mathsf C_5\approx2.2691$ and $\mathsf C_6\approx2.2027$.

The following lemma plays a crucial role in the proof of the main results. Its point is that the bound does not depend on the order $a$.

\begin{lemma}\label{lem:HY}
Let $p>2$. Then for any $a\in\Z$ the inequality
\[
\int_0^\infty|J_a(t)|^p\,dt\leq\mathsf C_p
\]
holds.
\end{lemma}

\begin{proof}
Since $|J_{-a}|=|J_a|$, we may assume $a\geq0$. Let $T_a(u)=\cos(a\arccos u)$, $u\in[-1,1]$, be the Chebyshev polynomial of the first kind; note that $|T_a(u)|\leq1$. We start from the integral representation \cite[(10.9.2)]{DLMF}
\[
J_a(x)=\frac{i^{-a}}{\pi}\int_0^\pi e^{ix\cos\varphi}\cos(a\varphi)\,d\varphi,\qquad x\in\R .
\]
The change of variable $u=\cos\varphi$, $d\varphi=-du/\sqrt{1-u^2}$, $\cos(a\varphi)=T_a(u)$, gives
\begin{equation}\label{eq:JasFourier}
i^aJ_a(x)=\int_\R e^{ixu}g_a(u)\,du,\qquad g_a(u)=\frac{\mathbf 1_{(-1,1)}(u)\,T_a(u)}{\pi\sqrt{1-u^2}}.
\end{equation}

For $g\in L_1(\R)$ put $(\mathcal Fg)(x)=\int_\R e^{ixu}g(u)\,du$. Then $\|\mathcal Fg\|_{L_\infty}\leq\|g\|_{L_1}$, and by the Plancherel theorem $\|\mathcal Fg\|_{L_2}=(2\pi)^{1/2}\|g\|_{L_2}$ for $g\in L_1\cap L_2$. By the Riesz--Thorin interpolation theorem we obtain the Hausdorff--Young inequality
\begin{equation}\label{eq:HY}
\|\mathcal Fg\|_{L_p}\leq(2\pi)^{1/p}\|g\|_{L_{p'}},\qquad 2\leq p\leq\infty,\quad p'=\frac{p}{p-1},
\end{equation}
for $g\in L_1(\R)\cap L_{p'}(\R)$.

Let $p>2$, so that $1<p'<2$. Since $|T_a|\leq1$, the substitution $u^2=s$ gives
\[
\|g_a\|_{L_{p'}}^{p'}\leq\pi^{-p'}\int_{-1}^1(1-u^2)^{-p'/2}\,du=\pi^{-p'}\int_0^1s^{-1/2}(1-s)^{-p'/2}\,ds=\pi^{-p'}B\Big(\frac12,1-\frac{p'}2\Big),
\]
which is finite because $p'/2<1$, and $1-\frac{p'}{2}=\frac{p-2}{2(p-1)}$. In the same way $g_a\in L_1(\R)$, so (\ref{eq:HY}) applies to $g_a$. Since $|J_a(-x)|=|J_a(x)|$, it follows from (\ref{eq:JasFourier}) and (\ref{eq:HY}) that
\[
\int_0^\infty|J_a(t)|^p\,dt=\frac12\int_\R|J_a(x)|^p\,dx=\frac12\|\mathcal Fg_a\|_{L_p}^p\leq\pi\,\|g_a\|_{L_{p'}}^p .
\]
Finally, $\|g_a\|_{L_{p'}}^p=\big(\|g_a\|_{L_{p'}}^{p'}\big)^{p/p'}\leq\pi^{-p}B\big(\frac12,\frac{p-2}{2(p-1)}\big)^{p-1}$, since $p/p'=p-1$. Hence
\[
\int_0^\infty|J_a(t)|^p\,dt\leq\pi^{1-p}B\Big(\frac12,\frac{p-2}{2(p-1)}\Big)^{p-1}=\mathsf C_p .
\]
The proof is complete.
\end{proof}

\begin{corollary}\label{cor:Ld}
Let $d\geq3$. Then for any $x\in\Z^d$
\begin{equation}\label{eq:LHolder}
L(x)\leq\prod_{j=1}^d\Big(\int_0^\infty|J_{|x_j|}(t)|^d\,dt\Big)^{1/d},
\end{equation}
and hence $L_d\leq\mathsf C_d<\infty$. In particular,
\[
L_3\leq\mathsf C_3=\frac{1}{\pi^2}B\Big(\frac12,\frac14\Big)^2=2.78641\ldots
\]
\end{corollary}

\begin{proof}
The integrand in (\ref{eq:Ldef}) is the product of the $d$ non-negative functions $t\mapsto|J_{|x_j|}(t)|$, $j=1,\dots,d$. Applying the H\"older inequality on $(0,\infty)$ with $d$ factors, each in $L_d(0,\infty)$, we obtain (\ref{eq:LHolder}). Since $d\geq3>2$, lemma~\ref{lem:HY} with $p=d$ bounds each factor on the right-hand side of (\ref{eq:LHolder}) by $\mathsf C_d^{1/d}$, uniformly in $x_j$. Hence $L(x)\leq\mathsf C_d$ for all $x\in\Z^d$, that is, $L_d\leq\mathsf C_d$. For $d=3$ we have $\frac{p-2}{2(p-1)}=\frac14$, which gives the value of $\mathsf C_3$.
\end{proof}

\begin{remark}
For $d\leq2$ we have $L(0)=\int_0^\infty|J_0(\tau)|^d\,d\tau=\infty$, since $|J_0(x)|^d$ behaves as $x^{-d/2}$ times an oscillating factor with positive mean. Thus $L_d<\infty$ if and only if $d\geq3$. Note also that for $d\leq3$ we have $\int_0^\infty\kappa(\tau)\,d\tau=\infty$; the finiteness of $L_3$ is due to the fact that the supremum over the lattice is taken after the time integration.
\end{remark}

\subsection{Spatial decay}
The following lemma is used only in part (b) of corollary~\ref{cor:conditions}. Its proof, which relies on the inequalities of lemma~\ref{lem:bessel3} in appendix~A, is given there.

\begin{lemma}\label{lem:spatial}
Let $p\geq3$. There exists $C_p'>0$ such that $\int_0^\infty|J_a(t)|^p\,dt\leq C_p'(1+|a|)^{-(p-2)/3}$ for all $a\in\Z$. Consequently, for $d\geq3$ there exists $C_d'>0$ such that
\[
L(x)\leq C_d'\prod_{j=1}^d(1+|x_j|)^{-\frac{d-2}{3d}},\qquad x\in\Z^d,
\]
and $L\in\ell_r(\Z^d)$ for any $r>\frac{3d}{d-2}$.
\end{lemma}

\section{Statement of the main results}

For $V\colon\Z^d\to\R$ we set
\begin{equation}\label{eq:Qdef}
Q(V)=\sup_{n\in\Z^d}\sum_{m\in\Z^d}L(n-m)\,|V(m)|.
\end{equation}
The number $Q(V)$ is a lattice analogue of the global Kato norm $\sup_x\int|V(y)||x-y|^{-1}dy$ in $\R^3$: the function $L(x)$ plays the role of the kernel $(4\pi|x|)^{-1}$ of the resolvent $(-\Delta)^{-1}$ (indeed $|(H_0-z)^{-1}(n,m)|\leq L(n-m)$, see (\ref{eq:Gbound}) below). Since $L(0)>0$, the inequality $Q(V)<\infty$ implies $\|V\|_{\ell_\infty}\leq Q(V)/L(0)$.

\begin{assumption}\label{ass:Q}
The function $V\colon\Z^d\to\R$ satisfies $Q(V)<1$.
\end{assumption}

Set $\sigma=d/3$ and
\[
C_\sigma(q)=\sum_{k=0}^\infty(k+1)^{1+\sigma}q^k,\qquad 0\leq q<1.
\]

The following theorem is the main result of this paper.

\begin{theorem}\label{thm:main}
Let $d\geq3$ and assumption~\ref{ass:Q} be fulfilled. Then for all $t\in\R$ the inequality
\[
\|e^{-itH}\|_{\oneinf}\leq A_d\,C_{d/3}\big(Q(V)\big)\,\jap t^{-d/3}
\]
holds. In particular, for $d=3$
\[
\|e^{-itH}\|_{\oneinf}\leq\sqrt2\,\frac{1+Q(V)}{(1-Q(V))^3}\,\jap t^{-1},\qquad t\in\R.
\]
\end{theorem}

The following corollary gives explicit sufficient conditions for assumption~\ref{ass:Q}.

\begin{corollary}\label{cor:conditions}
Let $d\geq3$.
\begin{enumerate}[label=(\alph*)]
\item The inequality $Q(V)\leq\mathsf C_d\|V\|_{\ell_1}$ holds. In particular, the assertion of theorem~\ref{thm:main} holds if $\|V\|_{\ell_1(\Z^d)}<\mathsf C_d^{-1}$; for $d=3$ this condition reads $\|V\|_{\ell_1(\Z^3)}<0.3588$.
\item For any $1\leq p<\frac{3d}{2d+2}$ there exists $\varepsilon_{d,p}>0$ such that $\|V\|_{\ell_p(\Z^d)}<\varepsilon_{d,p}$ implies $Q(V)<1$. For $d=3$ this covers $1\leq p<\frac98$.
\end{enumerate}
\end{corollary}

The decay rate in theorem~\ref{thm:main} is optimal.

\begin{theorem}\label{thm:sharp}
Let $d\geq1$ and $V\colon\Z^d\to\R$ be a bounded function such that $V(n)\to0$ as $|n|\to\infty$. Then for all $t\in\R$
\[
\|e^{-itH}\|_{\oneinf}\geq\|e^{-itH_0}\|_{\oneinf},
\]
and
\[
\liminf_{|t|\to\infty}|t|^{d/3}\,\|e^{-itH}\|_{\oneinf}\geq\big(2^{1/3}\operatorname{Ai}(0)\big)^d,\qquad 2^{1/3}\operatorname{Ai}(0)=\frac{2^{1/3}}{3^{2/3}\Gamma(2/3)}=0.4473\ldots
\]
\end{theorem}

Let $R_0(z)=(H_0-z)^{-1}$ and $R(z)=(H-z)^{-1}$, $z\in\C\setminus\R$, and let
\[
W_\pm=\slim_{t\to\pm\infty}e^{itH}e^{-itH_0}
\]
be the wave operators.

\begin{theorem}\label{thm:scatt}
Let $d\geq3$ and assumption~\ref{ass:Q} be fulfilled, and put $Q=Q(V)$.
\begin{enumerate}[label=(\roman*)]
\item The inequality $\sup_{z\in\C\setminus\R}\|R(z)\|_{\oneinf}\leq L_d/(1-Q)$ holds. For any $E\in\R$, including the thresholds $E\in\mathcal T_d$, the kernels $R(E\pm i\varepsilon)(n,m)$ have limits as $\varepsilon\downarrow0$, and the limits satisfy the same bound.
\item The wave operators $W_\pm$ exist and are unitary, $H=W_\pm H_0W_\pm^*$, and $\sigma(H)=\sigma_{ac}(H)=[0,2d]$.
\item For all $n,m\in\Z^d$ the kernel of $W_+$ has the representation
\[
W_+(n,m)=\delta_{nm}+\sum_{k=1}^\infty i^k\,w_k(n,m),\qquad |w_k(n,m)|\leq Q^k,
\]
where $w_k$ are the explicit integrals of products of Bessel functions defined in (\ref{eq:wk}) below. Moreover $W_-(n,m)=\overline{W_+(n,m)}$ and $\|W_\pm-I\|_{\oneinf}\leq Q/(1-Q)$.
\item If, in addition, $V\in\ell_1(\Z^d)$, then
\[
W_\pm(n,m)=\delta_{nm}-\frac{1}{(2\pi)^d}\int_{\T^d}\big(R(\omega(\theta)\mp i0)V\varphi_\theta\big)(n)\,e^{-im\cdot\theta}\,d\theta,\qquad \varphi_\theta(n)=e^{in\cdot\theta}.
\]
\end{enumerate}
\end{theorem}

Finally, the restriction $d\geq3$ in theorems~\ref{thm:main} and~\ref{thm:scatt} cannot be removed.

\begin{proposition}\label{prop:lowdim}
Let $d\in\{1,2\}$ and $V\in\ell_1(\Z^d)$ be a real-valued function, $V\not\equiv0$. Then the operator $H$ has an eigenvalue outside $[0,2d]$. If $\sum_nV(n)=0$, then $H$ has eigenvalues both below $0$ and above $2d$. Consequently, $\|e^{-itH}\|_{\oneinf}$ does not tend to zero as $|t|\to\infty$, however small $\|V\|_{\ell_1}$ is.
\end{proposition}

\section{Proof of the dispersive estimate}

\subsection{Proof of theorem~\ref{thm:main}}
\emph{Preliminaries.} Since $V$ is real and bounded, $H$ is a bounded self-adjoint operator. Since $H$ is a real symmetric matrix, the kernel of $e^{-itH}$ is the complex conjugate of the kernel of $e^{itH}$, so $\|e^{-itH}\|_{\oneinf}=\|e^{itH}\|_{\oneinf}$. Since also $\jap{-t}=\jap t$, it suffices to consider $t\geq0$. For $t=0$ the assertion is trivial, because $\|I\|_{\oneinf}=1\leq A_dC_{d/3}(Q(V))$. Let $t>0$ and put $\sigma=d/3$.

Iterating the Duhamel formula $e^{-itH}=e^{-itH_0}-i\int_0^te^{-i(t-s)H_0}Ve^{-isH}\,ds$, we obtain the Dyson expansion
\begin{equation}\label{eq:dyson}
e^{-itH}=\sum_{k=0}^\infty U_k(t),\qquad U_0(t)=e^{-itH_0},
\end{equation}
\[
U_k(t)=(-i)^k\int_{0<s_1<\dots<s_k<t}e^{-i(t-s_k)H_0}V\,e^{-i(s_k-s_{k-1})H_0}V\cdots V\,e^{-i(s_2-s_1)H_0}V\,e^{-is_1H_0}\,ds_1\cdots ds_k .
\]
Since the integrand has norm at most $\|V\|_{\ell_\infty}^k$ and the simplex has volume $t^k/k!$, we have $\|U_k(t)\|\leq(\|V\|_{\ell_\infty}t)^k/k!$. The remainder after $N$ iterations is bounded in the same way by $(\|V\|_{\ell_\infty}t)^N/N!$. Hence the series (\ref{eq:dyson}) converges in the operator norm of $\ell_2(\Z^d)$.

\emph{The kernel of $U_k(t)$.} Fix $k\geq1$ and $n,m\in\Z^d$, and put $p_0=m$, $p_{k+1}=n$. We introduce the time increments
\[
\tau_0=s_1,\qquad \tau_j=s_{j+1}-s_j\ \ (1\leq j\leq k-1),\qquad \tau_k=t-s_k,
\]
which satisfy $\tau_j\geq0$ and $\tau_0+\dots+\tau_k=t$. Since the kernel of $e^{-i\tau H_0}$ is $K_\tau(n-m)$ and $V$ is diagonal, the kernel of the integrand in $U_k(t)$ is
\[
(-i)^k\sum_{p_1,\dots,p_k\in\Z^d}\ \prod_{j=1}^kV(p_j)\prod_{j=0}^kK_{\tau_j}(p_{j+1}-p_j).
\]
We shall show below that
\begin{equation}\label{eq:majorant}
\sum_{p_1,\dots,p_k}\prod_{j=1}^k|V(p_j)|\int_{0<s_1<\dots<s_k<t}\prod_{j=0}^k\big|K_{\tau_j}(p_{j+1}-p_j)\big|\,ds_1\cdots ds_k\leq A_d(k+1)^{1+\sigma}Q(V)^k\jap t^{-\sigma}.
\end{equation}
Since the kernel of a bounded operator is a continuous linear functional of the operator, the kernel of the norm-convergent integral $U_k(t)$ is the integral of the kernels. By (\ref{eq:majorant}) and the Fubini theorem, we may then interchange the integral with the sum over $p_1,\dots,p_k$. Hence (\ref{eq:majorant}) gives
\begin{equation}\label{eq:Ukbound}
\sup_{n,m}|U_k(t)(n,m)|\leq A_d\,(k+1)^{1+\sigma}Q(V)^k\jap t^{-\sigma}.
\end{equation}
For $k=0$ this inequality is lemma~\ref{lem:free}.

\emph{Decomposition according to the longest time interval.} Fix $p_1,\dots,p_k$ and abbreviate $F_j(\tau)=|K_\tau(p_{j+1}-p_j)|$. Let $S_t=\{0<s_1<\dots<s_k<t\}$. Since $\tau_0+\dots+\tau_k=t$, at least one increment satisfies $\tau_i\geq t/(k+1)$, so $S_t\subset\bigcup_{i=0}^kS_t^{(i)}$ with $S_t^{(i)}=\{s\in S_t:\tau_i\geq t/(k+1)\}$. Hence
\[
\int_{S_t}\prod_{j=0}^kF_j(\tau_j)\,ds\leq\sum_{i=0}^k\int_{S_t^{(i)}}\prod_{j=0}^kF_j(\tau_j)\,ds.
\]
Fix $i$. On $S_t^{(i)}$, since $\jap\cdot$ is increasing on $[0,\infty)$ and $1+t^2/(k+1)^2\geq(1+t^2)/(k+1)^2$, lemma~\ref{lem:free} gives
\[
F_i(\tau_i)\leq\kappa(\tau_i)\leq A_d\jap{t/(k+1)}^{-\sigma}\leq A_d(k+1)^\sigma\jap t^{-\sigma}.
\]
The map $(s_1,\dots,s_k)\mapsto(\tau_j)_{j\ne i}$ is affine and invertible with integer coefficients, and its inverse also has integer coefficients. Indeed, $s_1,\dots,s_i$ are recovered from $\tau_0,\dots,\tau_{i-1}$ by $s_j=\tau_0+\dots+\tau_{j-1}$, and $s_{i+1},\dots,s_k$ from $\tau_{i+1},\dots,\tau_k$ by $s_j=t-\tau_j-\dots-\tau_k$. Hence its Jacobian determinant is $\pm1$. It maps $S_t$ into $[0,\infty)^k$. Therefore
\[
\int_{S_t^{(i)}}\prod_{j=0}^kF_j(\tau_j)\,ds\leq A_d(k+1)^\sigma\jap t^{-\sigma}\prod_{j\ne i}\int_0^\infty F_j(\tau)\,d\tau=A_d(k+1)^\sigma\jap t^{-\sigma}\prod_{j\ne i}L(p_{j+1}-p_j),
\]
by the definition (\ref{eq:Ldef}) of $L$.

\emph{Summation along two chains.} Fix $i\in\{0,\dots,k\}$. We claim that
\begin{equation}\label{eq:chains}
\sum_{p_1,\dots,p_k}\prod_{j=1}^k|V(p_j)|\prod_{j\ne i}L(p_{j+1}-p_j)\leq Q(V)^k.
\end{equation}
Removing the edge $(p_i,p_{i+1})$ splits the path $p_0=m,p_1,\dots,p_k,p_{k+1}=n$ into the left chain $p_0,\dots,p_i$ and the right chain $p_{i+1},\dots,p_{k+1}$. In (\ref{eq:chains}) the variable $p_i$ (if $i\geq1$) occurs only in the factor $|V(p_i)|L(p_i-p_{i-1})$. By (\ref{eq:Qdef}) and $L(x)=L(-x)$,
\[
\sum_{p_i}|V(p_i)|L(p_i-p_{i-1})\leq Q(V)
\]
uniformly in $p_{i-1}$. After this summation, $p_{i-1}$ occurs only in $|V(p_{i-1})|L(p_{i-1}-p_{i-2})$, and we sum over it in the same way, and so on down to $p_1$. Similarly, $p_{i+1}$ (if $i\leq k-1$) occurs only in $|V(p_{i+1})|L(p_{i+2}-p_{i+1})$, and we sum successively over $p_{i+1},p_{i+2},\dots,p_k$, the last factor being $L(n-p_k)$. Each of the $k$ summations contributes at most $Q(V)$, which proves (\ref{eq:chains}).

Combining the estimate for the integrals over $S_t^{(i)}$ with (\ref{eq:chains}) and summing over the $k+1$ values of $i$, we obtain (\ref{eq:majorant}).

\emph{Summation of the series.} Let $f\in\ell_1(\Z^d)\subset\ell_2(\Z^d)$. Since $U_k(t)$ is bounded in $\ell_2$ and its kernel is bounded, $(U_k(t)f)(n)=\sum_mU_k(t)(n,m)f(m)$, and by (\ref{eq:Ukbound})
\[
\|U_k(t)f\|_{\ell_\infty}\leq A_d(k+1)^{1+\sigma}Q(V)^k\jap t^{-\sigma}\|f\|_{\ell_1}.
\]
The series $\sum_kU_k(t)f$ converges to $e^{-itH}f$ in $\ell_2$, hence pointwise, and since $Q(V)<1$ the series of the $\ell_\infty$ norms converges. Therefore
\[
\|e^{-itH}f\|_{\ell_\infty}\leq A_d\jap t^{-\sigma}\sum_{k=0}^\infty(k+1)^{1+\sigma}Q(V)^k\|f\|_{\ell_1}=A_dC_{d/3}\big(Q(V)\big)\jap t^{-d/3}\|f\|_{\ell_1}.
\]
For $d=3$ we have $\sigma=1$, $A_3=\sqrt2$ and $\sum_{k\geq0}(k+1)^2q^k=(1+q)/(1-q)^3$. The proof is complete. \qed

\begin{remark}\label{rem:log}
The standard argument estimates every factor in (\ref{eq:majorant}) by $\kappa(\tau_j)$ and uses the inequality $\int_0^t\jap{t-s}^{-\sigma}\jap s^{-\sigma}ds\leq C\jap t^{-\sigma}$, which holds only for $\sigma>1$, that is, for $d\geq4$. For $\sigma=1$ the convolution gives only $C\jap t^{-1}\log(2+t)$, and the bound for the $k$-th term grows as $(\log t)^k/t$. Note that the Dyson series itself converges in the operator norm of $\ell_2$ for any fixed $t$; it is the uniform-in-time majorant which fails. The proof above avoids this difficulty by using the decay of $\kappa$ for one factor only, and the integrability of $|K_\tau(x)|$ for each fixed $x$ for all the other factors.
\end{remark}

\subsection{Proof of corollary~\ref{cor:conditions}}
(a) Let $n\in\Z^d$. By corollary~\ref{cor:Ld}, $L(n-m)\leq L_d\leq\mathsf C_d$ for all $m$, hence
\[
\sum_mL(n-m)|V(m)|\leq L_d\|V\|_{\ell_1}\leq\mathsf C_d\|V\|_{\ell_1}.
\]
Taking the supremum over $n$ gives $Q(V)\leq\mathsf C_d\|V\|_{\ell_1}$. Consequently, assumption~\ref{ass:Q} holds if $\|V\|_{\ell_1}<\mathsf C_d^{-1}$. For $d=3$ we have $\mathsf C_3^{-1}=\pi^2/B(\frac12,\frac14)^2=0.35888\ldots$, which gives the condition $\|V\|_{\ell_1(\Z^3)}<0.3588$.

(b) Let $1\leq p<\frac{3d}{2d+2}$ and let $p'\in(1,\infty]$ be the conjugate exponent, $\frac1p+\frac1{p'}=1$. Then
\[
\frac1{p'}=1-\frac1p<1-\frac{2d+2}{3d}=\frac{d-2}{3d},
\]
that is, $p'>\frac{3d}{d-2}$ (with $p'=\infty$ for $p=1$). By lemma~\ref{lem:spatial}, $L\in\ell_{p'}(\Z^d)$; for $p=1$ this is just $L_d<\infty$. By the H\"older inequality and the translation invariance of the $\ell_{p'}$ norm, for every $n\in\Z^d$,
\[
\sum_mL(n-m)|V(m)|\leq\|L(n-\cdot)\|_{\ell_{p'}}\|V\|_{\ell_p}=\|L\|_{\ell_{p'}}\|V\|_{\ell_p}.
\]
Hence $Q(V)\leq\|L\|_{\ell_{p'}}\|V\|_{\ell_p}$, and assumption~\ref{ass:Q} holds whenever $\|V\|_{\ell_p}<\varepsilon_{d,p}:=\|L\|_{\ell_{p'}}^{-1}$. For $d=3$ we have $\frac{3d}{2d+2}=\frac98$. \qed

\subsection{Strichartz estimates}
We say that a pair $(q,r)$ is admissible if
\[
2\leq q,r\leq\infty,\qquad \frac1q+\frac{d}{3r}=\frac d6,\qquad (q,r,d)\ne(2,\infty,3).
\]

\begin{corollary}\label{cor:strichartz}
Let $d\geq3$ and assumption~\ref{ass:Q} be fulfilled, and let $(q,r)$ be admissible. Then
\[
\|e^{-itH}f\|_{L_q(\R;\ell_r(\Z^d))}\leq C\|f\|_{\ell_2},\qquad f\in\ell_2(\Z^d),
\]
where $C$ depends only on $d$, $q$ and $Q(V)$. For $d\geq4$ the admissible pairs include the endpoint $(q,r)=(2,\frac{2d}{d-3})$; for $d=3$ the endpoint $(2,\infty)$ is excluded.
\end{corollary}

\begin{proof}
Put $U(t)=e^{-itH}$, $t\in\R$. Since $V$ is real and bounded, $H$ is a bounded self-adjoint operator, so $U(t)$ is unitary in $\ell_2(\Z^d)$ and
\[
\|U(t)f\|_{\ell_2}=\|f\|_{\ell_2}.
\]
Moreover, $U(t)U(s)^*=e^{-i(t-s)H}$, and by theorem~\ref{thm:main} and the inequality $\jap\tau\geq|\tau|$,
\[
\|U(t)U(s)^*g\|_{\ell_\infty}\leq A_dC_{d/3}\big(Q(V)\big)\,|t-s|^{-d/3}\|g\|_{\ell_1},\qquad t\ne s,\ g\in\ell_1(\Z^d).
\]
These are the energy and decay hypotheses of the abstract theorem of Keel and Tao \cite{KeelTao}, with the measure space $\Z^d$ (counting measure) and the decay exponent $\sigma=d/3$. In their notation, a pair $(q,r)$ is sharp $\sigma$-admissible if $q,r\geq2$, $(q,r,\sigma)\ne(2,\infty,1)$ and $\frac1q+\frac\sigma r=\frac\sigma2$; with $\sigma=d/3$ this is exactly our notion of admissibility. Their theorem yields the asserted estimate. The endpoint $q=2$ is admissible if and only if $\sigma>1$, that is, $d\geq4$; then $\frac{d}{3r}=\frac d6-\frac12=\frac{d-3}{6}$, i.e.\ $r=\frac{2d}{d-3}$. For $d=3$ the case $q=2$ forces $r=\infty$, which is the excluded case $(2,\infty,1)$. The theorem of Keel and Tao also gives the corresponding dual and inhomogeneous estimates.
\end{proof}

\section{Optimality of the decay rate}

\begin{proposition}\label{prop:freelower}
For any $d\geq1$,
\[
\liminf_{|t|\to\infty}|t|^{d/3}\kappa(t)\geq\big(2^{1/3}\operatorname{Ai}(0)\big)^d,\qquad 2^{1/3}\operatorname{Ai}(0)=0.4473\ldots
\]
\end{proposition}

\begin{proof}
Since $|K_{-t}(x)|=|K_t(x)|$, we have $\kappa(-t)=\kappa(t)$, and it suffices to consider $t\to+\infty$. For $t\geq1$ let $a=\lfloor t\rfloor\geq1$ and $\eta=t-a\in[0,1)$.

By the uniform asymptotic expansion of Bessel functions near the turning point \cite[(10.19.8)]{DLMF},
\begin{equation}\label{eq:airy}
J_a\big(a+\tau a^{1/3}\big)=2^{1/3}a^{-1/3}\operatorname{Ai}\big(-2^{1/3}\tau\big)+O(a^{-1}),\qquad a\to\infty,
\end{equation}
uniformly for $\tau$ in bounded subsets of $\R$. We apply (\ref{eq:airy}) with $\tau=\eta a^{-1/3}\in[0,1)$. Since $\operatorname{Ai}$ is smooth, $\operatorname{Ai}(-2^{1/3}\tau)=\operatorname{Ai}(0)+O(\tau)=\operatorname{Ai}(0)+O(a^{-1/3})$. Hence
\[
J_a(t)=2^{1/3}\operatorname{Ai}(0)\,a^{-1/3}+O(a^{-2/3}),\qquad t\to+\infty .
\]
Since $a^{-1/3}=t^{-1/3}(1+O(t^{-1}))$ and $\operatorname{Ai}(0)>0$, this gives
\[
|J_a(t)|=2^{1/3}\operatorname{Ai}(0)\,t^{-1/3}\big(1+O(t^{-1/3})\big).
\]
Choosing $x=(a,\dots,a)\in\Z^d$ in (\ref{eq:kernel}), we obtain
\[
\kappa(t)\geq|K_t(a,\dots,a)|=|J_a(t)|^d=\big(2^{1/3}\operatorname{Ai}(0)\big)^dt^{-d/3}\big(1+O(t^{-1/3})\big),
\]
which proves the assertion.
\end{proof}

\begin{proof}[Proof of theorem~\ref{thm:sharp}]
\emph{Translated operators.} For $b\in\Z^d$ let $(T_bf)(n)=f(n-b)$. The operator $T_b$ is unitary, $T_b\delta_m=\delta_{m+b}$, and $T_b$ commutes with $H_0$. Since $(T_b^{-1}VT_bf)(n)=V(n+b)f(n)$, we have
\[
T_b^{-1}HT_b=H_0+V_b=:H_b,\qquad V_b(n)=V(n+b).
\]
Consequently,
\begin{equation}\label{eq:transl}
e^{-itH_b}(n,m)=\big(e^{-itH}T_b\delta_m,T_b\delta_n\big)=e^{-itH}(n+b,m+b),\qquad n,m\in\Z^d.
\end{equation}

\emph{Strong convergence of the translated evolutions.} Let $f\in\ell_2(\Z^d)$. Since $V$ is bounded and $V(n+b)\to0$ for each fixed $n$ as $|b|\to\infty$, the dominated convergence theorem gives
\[
\|V_bf\|_{\ell_2}^2=\sum_n|V(n+b)|^2|f(n)|^2\to0,\qquad|b|\to\infty,
\]
the summands being bounded by $\|V\|_{\ell_\infty}^2|f(n)|^2$. Let $t>0$; the case $t<0$ is analogous. By the Duhamel formula
\[
e^{-itH_b}f-e^{-itH_0}f=-i\int_0^te^{-i(t-s)H_b}V_be^{-isH_0}f\,ds,
\]
and since $e^{-i(t-s)H_b}$ is unitary,
\[
\|e^{-itH_b}f-e^{-itH_0}f\|_{\ell_2}\leq\int_0^t\|V_be^{-isH_0}f\|_{\ell_2}\,ds .
\]
For each $s$ the integrand tends to zero as $|b|\to\infty$ (apply the previous observation to $e^{-isH_0}f$), and it is bounded by $\|V\|_{\ell_\infty}\|f\|_{\ell_2}$. By the dominated convergence theorem on $[0,t]$, $e^{-itH_b}f\to e^{-itH_0}f$ in $\ell_2$ as $|b|\to\infty$.

\emph{The lower bound.} For an operator $T$ we have $\|T\|_{\oneinf}=\sup_{n,m}|T(n,m)|$, since $\ell_1(\Z^d)$ is spanned by the $\delta_m$ with $\|\delta_m\|_{\ell_1}=1$. By the strong convergence $e^{-itH_b}\to e^{-itH_0}$ established above, applied to $f=\delta_m$, and by (\ref{eq:transl}), for all $n,m\in\Z^d$,
\[
K_t(n-m)=e^{-itH_0}(n,m)=\lim_{|b|\to\infty}e^{-itH_b}(n,m)=\lim_{|b|\to\infty}e^{-itH}(n+b,m+b).
\]
Since $|e^{-itH}(n+b,m+b)|\leq\|e^{-itH}\|_{\oneinf}$ for every $b$, it follows that $|K_t(n-m)|\leq\|e^{-itH}\|_{\oneinf}$. Taking the supremum over $n,m$ gives
\[
\|e^{-itH_0}\|_{\oneinf}=\kappa(t)\leq\|e^{-itH}\|_{\oneinf},\qquad t\in\R .
\]
Together with proposition~\ref{prop:freelower} this completes the proof.
\end{proof}

\begin{remark}
Theorem~\ref{thm:sharp} requires neither the smallness of $V$ nor the condition $d\geq3$. Combined with theorem~\ref{thm:main}, it shows that for $d\geq3$ and any $V$ satisfying assumption~\ref{ass:Q} and $V(n)\to0$ as $|n|\to\infty$,
\[
\big(2^{1/3}\operatorname{Ai}(0)\big)^d\leq\liminf_{|t|\to\infty}|t|^{d/3}\|e^{-itH}\|_{\oneinf}\leq\limsup_{|t|\to\infty}|t|^{d/3}\|e^{-itH}\|_{\oneinf}\leq A_d\,C_{d/3}\big(Q(V)\big).
\]
Thus the decay rate $|t|^{-d/3}$ of theorem~\ref{thm:main} cannot be improved for any such potential.
\end{remark}

\section{Resolvent estimates and the absolutely continuous spectrum}

Throughout this section and section~6 we assume that $d\geq3$ and that assumption~\ref{ass:Q} is fulfilled, and put $Q=Q(V)$.

\subsection{Resolvent estimates up to the thresholds}
Recall that $T(n,m)=(T\delta_m,\delta_n)$ denotes the kernel of an operator $T$. Since $R_0(z)$ commutes with translations, its kernel has the form $R_0(z)(n,m)=G_z(n-m)$, where $G_z=R_0(z)\delta_0\in\ell_2(\Z^d)$.

\begin{lemma}\label{lem:G}
Let $d\geq3$.
\begin{enumerate}[label=(\alph*)]
\item For $z\in\C\setminus\R$ and $x\in\Z^d$,
\begin{equation}\label{eq:Grep}
G_z(x)=i\int_0^\infty e^{itz}K_t(x)\,dt\quad(\operatorname{Im}z>0),\qquad
G_z(x)=-i\int_0^\infty e^{-itz}K_{-t}(x)\,dt\quad(\operatorname{Im}z<0),
\end{equation}
and
\begin{equation}\label{eq:Gbound}
|G_z(x)|\leq L(x)\leq L_d.
\end{equation}
\item For every $E\in\R$, including the thresholds $E\in\mathcal T_d$, and every $x\in\Z^d$, the limits
\[
G_{E\pm i0}(x)=\lim_{\varepsilon\downarrow0}G_{E\pm i\varepsilon}(x)
\]
exist, are given by the absolutely convergent integrals
\[
G_{E+i0}(x)=i\int_0^\infty e^{itE}K_t(x)\,dt,\qquad G_{E-i0}(x)=-i\int_0^\infty e^{-itE}K_{-t}(x)\,dt,
\]
and satisfy $|G_{E\pm i0}(x)|\leq L(x)$.
\end{enumerate}
\end{lemma}

\begin{proof}
(a) Let $\operatorname{Im}z>0$. For $\lambda\in\R$ we have $i\int_0^\infty e^{it(z-\lambda)}\,dt=(\lambda-z)^{-1}$, and $|e^{it(z-\lambda)}|=e^{-t\operatorname{Im}z}$. By the spectral theorem,
\[
R_0(z)=i\int_0^\infty e^{itz}e^{-itH_0}\,dt,
\]
the integral converging in the operator norm. Taking the kernels, which are continuous linear functionals of the operator, we obtain the first formula in (\ref{eq:Grep}). For $\operatorname{Im}z<0$ we use in the same way $-i\int_0^\infty e^{it(\lambda-z)}\,dt=(\lambda-z)^{-1}$, which gives $R_0(z)=-i\int_0^\infty e^{-itz}e^{itH_0}\,dt$; the kernel of $e^{itH_0}$ is $K_{-t}(n-m)$. Since $|e^{\pm itz}|\leq1$ in the respective half-planes and $|K_{-t}(x)|=|K_t(x)|$, (\ref{eq:Gbound}) follows from the definition (\ref{eq:Ldef}) of $L$ and from corollary~\ref{cor:Ld}.

(b) Let $z=E+i\varepsilon$, $\varepsilon>0$. The integrand $e^{itE}e^{-\varepsilon t}K_t(x)$ converges to $e^{itE}K_t(x)$ as $\varepsilon\downarrow0$ for every $t\geq0$ and is bounded by $|K_t(x)|$, which is integrable on $(0,\infty)$ by corollary~\ref{cor:Ld}, since $d\geq3$. The dominated convergence theorem gives the assertion for $G_{E+i0}$; the case of $G_{E-i0}$ is analogous.
\end{proof}

Note that the existence of the boundary values $G_{E\pm i0}(x)$ at the thresholds does not imply that $G_{E\pm i0}(x)$ is smooth in $E$ there.

\begin{proof}[Proof of theorem~\ref{thm:scatt}, part (i)]
\emph{The operator $R_0(z)V$ on $\ell_\infty$.} Let $z\in\C\setminus\R$ and $g\in\ell_\infty(\Z^d)$. By (\ref{eq:Gbound}),
\[
\sum_m|G_z(n-m)V(m)g(m)|\leq\sum_mL(n-m)|V(m)|\,\|g\|_{\ell_\infty}\leq Q\|g\|_{\ell_\infty}.
\]
Hence the series $(T_zg)(n)=\sum_mG_z(n-m)V(m)g(m)$ converges absolutely and defines an operator $T_z$ on $\ell_\infty(\Z^d)$ with
\begin{equation}\label{eq:Tcontr}
\|T_z\|_{\ell_\infty\to\ell_\infty}\leq Q.
\end{equation}
For $g\in\ell_2(\Z^d)$ we have $T_zg=R_0(z)Vg$, since $G_z\in\ell_2(\Z^d)$ and the kernel representation of the bounded operator $R_0(z)$ on $\ell_2$ is then absolutely convergent. Similarly, for $f\in\ell_1(\Z^d)$,
\begin{equation}\label{eq:R0l1}
\|R_0(z)f\|_{\ell_\infty}\leq\sup_n\sum_mL(n-m)|f(m)|\leq L_d\|f\|_{\ell_1}.
\end{equation}

\emph{The Neumann series.} Let $f\in\ell_1(\Z^d)\subset\ell_2(\Z^d)$. The second resolvent identity $R(z)=R_0(z)-R_0(z)VR(z)$ in $\ell_2$, iterated $N$ times, gives
\[
R(z)f=\sum_{k=0}^{N-1}(-R_0(z)V)^kR_0(z)f+(-R_0(z)V)^NR(z)f .
\]
Put $g=R(z)f\in\ell_2$. Since $(R_0(z)V)^Ng=T_z^{N-1}R_0(z)Vg$, by (\ref{eq:Tcontr}) we have
\[
\|(R_0(z)V)^Ng\|_{\ell_\infty}\leq Q^{N-1}\|R_0(z)Vg\|_{\ell_\infty}\leq Q^{N-1}\|R_0(z)\|\,\|V\|_{\ell_\infty}\|g\|_{\ell_2}\to0,\qquad N\to\infty,
\]
because $Q<1$. Hence
\begin{equation}\label{eq:Neumann}
R(z)f=\sum_{k=0}^\infty(-T_z)^kR_0(z)f,
\end{equation}
the series converging in $\ell_\infty$. By (\ref{eq:Tcontr}) and (\ref{eq:R0l1}),
\[
\|R(z)f\|_{\ell_\infty}\leq\sum_{k=0}^\infty Q^kL_d\|f\|_{\ell_1}=\frac{L_d}{1-Q}\|f\|_{\ell_1},
\]
that is, $\sup_{z\notin\R}\|R(z)\|_{\oneinf}\leq L_d/(1-Q)$.

\emph{The kernel.} Taking $f=\delta_m$ in (\ref{eq:Neumann}), we obtain $R(z)(n,m)=\sum_{k\geq0}r_k(z;n,m)$, where $r_0(z;n,m)=G_z(n-m)$ and, for $k\geq1$,
\[
r_k(z;n,m)=(-1)^k\sum_{p_1,\dots,p_k\in\Z^d}G_z(n-p_k)V(p_k)G_z(p_k-p_{k-1})V(p_{k-1})\cdots G_z(p_2-p_1)V(p_1)G_z(p_1-m).
\]
By (\ref{eq:Gbound}) the absolute value of each summand is bounded by
\[
M(p_1,\dots,p_k)=L(n-p_k)|V(p_k)|L(p_k-p_{k-1})\cdots|V(p_1)|L(p_1-m),
\]
which does not depend on $z$. To estimate $\sum M$, we bound $L(p_1-m)\leq L_d$ and then sum successively over $p_1,p_2,\dots,p_k$: by (\ref{eq:Qdef}) and $L(x)=L(-x)$, the sum over $p_j$ of $L(p_{j+1}-p_j)|V(p_j)|$ (with $p_{k+1}=n$) does not exceed $Q$. Hence
\begin{equation}\label{eq:rk}
\sum_{p_1,\dots,p_k}M(p_1,\dots,p_k)\leq Q^kL_d,\qquad |r_k(z;n,m)|\leq Q^kL_d .
\end{equation}

\emph{Boundary values.} Fix $E\in\R$, possibly a threshold, and $n,m\in\Z^d$. By lemma~\ref{lem:G}(b), each summand of $r_k(E\pm i\varepsilon;n,m)$ converges as $\varepsilon\downarrow0$, and by (\ref{eq:rk}) it is dominated by the summable function $M$, independent of $\varepsilon$. By the dominated convergence theorem (for the counting measure on $(\Z^d)^k$), $r_k(E\pm i\varepsilon;n,m)$ converges to the corresponding sum $r_k(E\pm i0;n,m)$ with $G_{E\pm i0}$ in place of $G_z$. Since $|r_k(E\pm i\varepsilon;n,m)|\leq Q^kL_d$ and $\sum_kQ^kL_d<\infty$, the dominated convergence theorem applied once more, now to the sum over $k$, shows that
\[
R(E\pm i0)(n,m):=\lim_{\varepsilon\downarrow0}R(E\pm i\varepsilon)(n,m)=\sum_{k=0}^\infty r_k(E\pm i0;n,m)
\]
exists and satisfies $|R(E\pm i0)(n,m)|\leq L_d/(1-Q)$. The proof is complete.
\end{proof}

\subsection{Absolute continuity of the spectrum}
The following proposition shows that the dispersive estimate alone implies the absolute continuity of the spectrum. Note that the absence of eigenvalues does not suffice for this, since it does not exclude singular continuous spectrum.

\begin{proposition}\label{prop:ac}
Let $d\geq3$, and let $H$ be a bounded self-adjoint operator in $\ell_2(\Z^d)$ such that $\|e^{-itH}\|_{\oneinf}\leq C\jap t^{-d/3}$. Then the spectrum of $H$ is purely absolutely continuous.
\end{proposition}

\begin{proof}
For $f\in\ell_1(\Z^d)$ let $\mu_f$ be the spectral measure of $f$. Its Fourier transform $\hat\mu_f(t)=(e^{-itH}f,f)$ satisfies $|\hat\mu_f(t)|\leq C\jap t^{-d/3}\|f\|_{\ell_1}^2$ and therefore belongs to $L_2(\R)$, since $d/3>1/2$. A finite measure whose Fourier transform belongs to $L_2(\R)$ is absolutely continuous (with an $L_2$ density). Hence $f\in\mathcal H_{ac}(H)$. Since $\ell_1(\Z^d)$ is dense in $\ell_2(\Z^d)$ and $\mathcal H_{ac}(H)$ is closed, we have $\mathcal H_{ac}(H)=\ell_2(\Z^d)$.
\end{proof}

\section{The wave operators}

\subsection{Existence and unitarity}
\begin{proof}[Proof of theorem~\ref{thm:scatt}, part (ii)]
\emph{Factorization.} By assumption~\ref{ass:Q}, $V$ is bounded: $\|V\|_{\ell_\infty}\leq Q/L(0)$. We write $V=B^*A$ with the bounded multiplication operators $A=|V|^{1/2}$ and $B=\sgn(V)|V|^{1/2}$; since $A$ and $B$ are real, $A^*=A$, $B^*=B$ and indeed $B^*A=\sgn(V)|V|=V$.

\emph{Uniform bounds.} Let $z\in\C\setminus\R$. The kernels of $AR_0(z)A^*$ and $AR_0(z)B^*$ are $|V(n)|^{1/2}G_z(n-m)|V(m)|^{1/2}$ and $|V(n)|^{1/2}G_z(n-m)\sgn V(m)|V(m)|^{1/2}$, respectively. By (\ref{eq:Gbound}) both are bounded in absolute value by
\[
k(n,m)=|V(n)|^{1/2}L(n-m)|V(m)|^{1/2}.
\]
If an operator $T$ has a kernel with $|T(n,m)|\leq k(n,m)$, then $|(Tf,g)|\leq(k|f|,|g|)$, so $\|T\|\leq\|k\|$, where $k$ also denotes the operator with kernel $k$. The kernel $k$ vanishes unless $n,m\in S=\operatorname{supp}V$, so it suffices to estimate $k$ on $\ell_2(S)$. There we apply the Schur test with the positive weight $h=|V|^{1/2}$:
\[
\sum_{m\in S}k(n,m)h(m)=|V(n)|^{1/2}\sum_mL(n-m)|V(m)|\leq Q\,h(n),\qquad n\in S,
\]
and, since $k(n,m)=k(m,n)$, the same inequality holds with the roles of $n$ and $m$ interchanged. Hence $\|k\|\leq Q$, and
\begin{equation}\label{eq:BSbound}
\sup_{z\notin\R}\|AR_0(z)A^*\|\leq Q,\qquad \sup_{z\notin\R}\|AR_0(z)B^*\|\leq Q<1.
\end{equation}
The same argument gives $\sup_{z\notin\R}\|BR_0(z)B^*\|\leq Q$, since $|B|=A$.

\emph{Smoothness.} A bounded operator $A$ is $H_0$-smooth in the sense of Kato if and only if
\[
\sup_{\lambda\in\R,\,\varepsilon>0}\big\|A\big(R_0(\lambda+i\varepsilon)-R_0(\lambda-i\varepsilon)\big)A^*\big\|<\infty
\]
\cite[\S XIII.7]{RS4}. By (\ref{eq:BSbound}) this supremum does not exceed $2Q$, and the same holds for $B$. Thus $A$ and $B$ are $H_0$-smooth.

\emph{Kato's theorem.} By the theorem of Kato on smooth perturbations \cite{Kato66} (see also \cite[\S XIII.7]{RS4}), the $H_0$-smoothness of $A$ and $B$ together with $\sup_{z\notin\R}\|AR_0(z)B^*\|<1$ imply that the wave operators $W_\pm=\slim_{t\to\pm\infty}e^{itH}e^{-itH_0}$ exist, are bounded and boundedly invertible, and satisfy $HW_\pm=W_\pm H_0$. Each $W_\pm$ is a strong limit of unitary operators, hence an isometry; an invertible isometry is unitary. Therefore $W_\pm$ are unitary and $H=W_\pm H_0W_\pm^*$.

\emph{The spectrum.} Since $H$ is unitarily equivalent to $H_0$, its spectrum and spectral type coincide with those of $H_0$, that is, $\sigma(H)=\sigma_{ac}(H)=[0,2d]$. Note that the absolute continuity of $\sigma(H)$ follows also from proposition~\ref{prop:ac} and theorem~\ref{thm:main}. The proof is complete.
\end{proof}

\begin{remark}
For $V\in\ell_1(\Z^d)$ the existence and completeness of $W_\pm$ follow also from the Kato--Rosenblum theorem, since $V$ is a trace class operator. Under assumption~\ref{ass:Q} the completeness together with $\mathcal H_{ac}(H)=\ell_2(\Z^d)$ gives the unitarity. Compare with \cite{KM,TadanoTaira}, where corresponding statements are obtained for small potentials from suitable $\ell_p$ classes.
\end{remark}

\subsection{The Born series}
Let $\Omega(t)=e^{itH}e^{-itH_0}$. Then $\Omega'(t)=i\Omega(t)V_I(t)$ with $V_I(t)=e^{itH_0}Ve^{-itH_0}$, and $\Omega(0)=I$. Iterating, we obtain for any finite $t>0$ the series
\[
\Omega(t)=I+\sum_{k=1}^\infty i^k\int_{0<s_1<\dots<s_k<t}e^{is_1H_0}V\,e^{i(s_2-s_1)H_0}V\cdots e^{i(s_k-s_{k-1})H_0}V\,e^{-is_kH_0}\,ds,
\]
which converges in the operator norm of $\ell_2(\Z^d)$. Accordingly, we define
\begin{equation}\label{eq:wk}
w_k(n,m)=\int_{0<s_1<\dots<s_k<\infty}\sum_{p_1,\dots,p_k}K_{-s_1}(n-p_1)V(p_1)K_{-(s_2-s_1)}(p_1-p_2)\cdots V(p_k)K_{s_k}(p_k-m)\,ds,
\end{equation}
where $K_t$ is given explicitly by (\ref{eq:kernel}).

\begin{proof}[Proof of theorem~\ref{thm:scatt}, part (iii)]
Let $w_k^{(t)}$ be defined by (\ref{eq:wk}) with the integration restricted to $s_k<t$. Put $\tau_1=s_1$ and $\tau_j=s_j-s_{j-1}$, $2\leq j\leq k$. We estimate the last factor by $|K_{s_k}(p_k-m)|\leq1$ and integrate each of the other factors over $\tau_j\in[0,\infty)$; this gives the bound $L(n-p_1)L(p_1-p_2)\cdots L(p_{k-1}-p_k)$. Summing along the chain beginning at $n$, as in the proof of theorem~\ref{thm:main}, we obtain
\[
|w_k^{(t)}(n,m)|\leq Q^k,\qquad |w_k(n,m)|\leq Q^k,
\]
uniformly in $t$. In particular, the integrand in (\ref{eq:wk}) is absolutely integrable, and $w_k^{(t)}(n,m)\to w_k(n,m)$ as $t\to\infty$. By part (ii), $(\Omega(t)\delta_m,\delta_n)\to W_+(n,m)$, and $(\Omega(t)\delta_m,\delta_n)=\delta_{nm}+\sum_ki^kw_k^{(t)}(n,m)$. The summable majorant $Q^k$ allows us to pass to the limit term by term.

Let $\mathcal C$ be the operator of complex conjugation. Since $H$ and $H_0$ are real, $\mathcal C\Omega(t)\mathcal C=\Omega(-t)$; hence $W_-=\mathcal CW_+\mathcal C$, that is, $W_-(n,m)=\overline{W_+(n,m)}$. Finally, $\|W_\pm-I\|_{\oneinf}=\sup_{n,m}|W_\pm(n,m)-\delta_{nm}|\leq\sum_{k\geq1}Q^k$. The proof is complete.
\end{proof}

\begin{remark}
Part (iii) of theorem~\ref{thm:scatt} gives the convergence of the Born series for the kernels uniformly in $(n,m)$, that is, in the norm of operators from $\ell_1$ to $\ell_\infty$. It does not give the convergence in the operator norm of $\ell_2$, nor the boundedness of $W_\pm$ in $\ell_p$, $p\ne2$.
\end{remark}

\subsection{The stationary representation}
\begin{proof}[Proof of theorem~\ref{thm:scatt}, part (iv)]
Recall that $T(n,m)=(T\delta_m,\delta_n)$ denotes the kernel of an operator $T$. By part (i), for every $E\in\R$ the limits $R(E\mp i0)(n,p)=\lim_{\varepsilon\downarrow0}R(E\mp i\varepsilon)(n,p)$ exist and $|R(E\mp i0)(n,p)|\leq L_d/(1-Q)$. Since $V\varphi_\theta\in\ell_1(\Z^d)$, the expression
\[
\big(R(E\mp i0)V\varphi_\theta\big)(n)=\sum_pR(E\mp i0)(n,p)V(p)e^{ip\cdot\theta}
\]
is an absolutely convergent series. This is the meaning of the formula in part (iv).

\emph{Abel regularization.} By part (ii), $\Omega(t)=e^{itH}e^{-itH_0}$ converges strongly to $W_+$ as $t\to+\infty$, and $\|\Omega(t)\|=1$. For $\varepsilon>0$ put
\[
W_{+,\varepsilon}=\varepsilon\int_0^\infty e^{-\varepsilon t}\,\Omega(t)\,dt,
\]
the integral converging in the operator norm. For $f\in\ell_2(\Z^d)$ the substitution $s=\varepsilon t$ gives
\[
\|W_{+,\varepsilon}f-W_+f\|\leq\int_0^\infty e^{-s}\,\|\Omega(s/\varepsilon)f-W_+f\|\,ds\to0,\qquad\varepsilon\downarrow0,
\]
by the dominated convergence theorem, since the integrand tends to zero for every $s>0$ and is bounded by $2\|f\|e^{-s}$. In particular $W_{+,\varepsilon}(n,m)\to W_+(n,m)$ for all $n,m$.

\emph{Integration by parts.} Since $H$ and $H_0$ are bounded, $\Omega$ is differentiable in the operator norm and $\Omega'(t)=ie^{itH}(H-H_0)e^{-itH_0}=ie^{itH}Ve^{-itH_0}$. Hence, for $T>0$,
\[
\varepsilon\int_0^Te^{-\varepsilon t}\Omega(t)\,dt=I-e^{-\varepsilon T}\Omega(T)+i\int_0^Te^{-\varepsilon t}e^{itH}Ve^{-itH_0}\,dt,
\]
and letting $T\to\infty$,
\[
W_{+,\varepsilon}=I+i\int_0^\infty e^{-\varepsilon t}e^{itH}Ve^{-itH_0}\,dt .
\]

\emph{The kernel of $W_{+,\varepsilon}$.} We have $e^{-itH_0}\delta_m=\sum_pK_t(p-m)\delta_p$, hence $Ve^{-itH_0}\delta_m=\sum_pV(p)K_t(p-m)\delta_p$, the series converging in $\ell_1$ and hence in $\ell_2$. Applying the bounded operator $e^{itH}$ and taking the inner product with $\delta_n$, we get
\[
\big(e^{itH}Ve^{-itH_0}\delta_m,\delta_n\big)=\sum_pe^{itH}(n,p)\,V(p)\,K_t(p-m).
\]
Inserting $K_t(p-m)=(2\pi)^{-d}\int_{\T^d}e^{i(p-m)\cdot\theta}e^{-it\omega(\theta)}\,d\theta$ we obtain
\[
W_{+,\varepsilon}(n,m)=\delta_{nm}+\frac{i}{(2\pi)^d}\int_0^\infty\!\!\int_{\T^d}\sum_pe^{-\varepsilon t}e^{-it\omega(\theta)}\,e^{itH}(n,p)\,V(p)\,e^{i(p-m)\cdot\theta}\,d\theta\,dt.
\]
Since $|e^{itH}(n,p)|\leq1$, the integrand is bounded by $e^{-\varepsilon t}|V(p)|$, which is integrable over $[0,\infty)\times\T^d\times\Z^d$ because $V\in\ell_1(\Z^d)$. By the Fubini theorem we may integrate first in $t$. For fixed $\theta$ and $p$, by the spectral theorem,
\[
i\int_0^\infty e^{-\varepsilon t}e^{-it\omega(\theta)}e^{itH}(n,p)\,dt
=\Big(i\int_0^\infty e^{it(H-\omega(\theta)+i\varepsilon)}\,dt\,\delta_p,\delta_n\Big)
=-\big((H-\omega(\theta)+i\varepsilon)^{-1}\delta_p,\delta_n\big),
\]
since $i\int_0^\infty e^{it(\lambda-\omega+i\varepsilon)}dt=-(\lambda-\omega+i\varepsilon)^{-1}$ for $\lambda\in\R$. The right-hand side equals $-R(\omega(\theta)-i\varepsilon)(n,p)$. Therefore
\[
W_{+,\varepsilon}(n,m)=\delta_{nm}-\frac1{(2\pi)^d}\int_{\T^d}\sum_pR\big(\omega(\theta)-i\varepsilon\big)(n,p)\,V(p)\,e^{ip\cdot\theta}\,e^{-im\cdot\theta}\,d\theta .
\]

\emph{The limit $\varepsilon\downarrow0$.} By part (i), the integrand converges to $R(\omega(\theta)-i0)(n,p)V(p)e^{i(p-m)\cdot\theta}$ for every $(\theta,p)$, and it is bounded by $(L_d/(1-Q))|V(p)|$, which is integrable over $\T^d\times\Z^d$. By the dominated convergence theorem and the convergence $W_{+,\varepsilon}(n,m)\to W_+(n,m)$,
\[
W_+(n,m)=\delta_{nm}-\frac{1}{(2\pi)^d}\int_{\T^d}\big(R(\omega(\theta)-i0)V\varphi_\theta\big)(n)\,e^{-im\cdot\theta}\,d\theta .
\]

\emph{The operator $W_-$.} By part (iii), $W_-(n,m)=\overline{W_+(n,m)}$. Since $H$ is a real symmetric matrix, $R(\bar z)(n,p)=\overline{R(z)(n,p)}$, and hence $\overline{R(E-i0)(n,p)}=R(E+i0)(n,p)$. Taking the complex conjugate of the last formula and making the change of variable $\theta\mapsto-\theta$, which leaves $\omega$ and the measure invariant, we obtain
\[
W_-(n,m)=\delta_{nm}-\frac{1}{(2\pi)^d}\int_{\T^d}\big(R(\omega(\theta)+i0)V\varphi_\theta\big)(n)\,e^{-im\cdot\theta}\,d\theta .
\]
The proof is complete.
\end{proof}

\begin{remark}
Passing to the limit in the identity $R=R_0-R_0VR$ in the same way, one checks that the functions $\psi_\pm(\cdot,\theta)=\varphi_\theta-R(\omega(\theta)\mp i0)V\varphi_\theta$ satisfy the Lippmann--Schwinger equation $\psi_\pm=\varphi_\theta-R_0(\omega(\theta)\mp i0)V\psi_\pm$, and $W_\pm(n,m)=(2\pi)^{-d}\int_{\T^d}\psi_\pm(n,\theta)e^{-im\cdot\theta}\,d\theta$.
\end{remark}

\begin{example}
Let $V=v\delta_0$ be a zero-range potential, $v\in\R$. Then $Q(V)=|v|L_d$, and assumption~\ref{ass:Q} is fulfilled if $|v|L_d<1$; by corollary~\ref{cor:Ld} it suffices that $|v|<\mathsf C_d^{-1}$. The resolvent has the form
\[
R(z)(n,m)=G_z(n-m)-\frac{v\,G_z(n)G_z(m)}{1+vG_z(0)},\qquad |1+vG_z(0)|\geq1-|v|L_d>0,
\]
uniformly in $z\notin\R$ and for the boundary values, including the thresholds. Thus, for small coupling, the Fredholm determinant $1+vG_z(0)$ does not vanish up to the thresholds, and no threshold resonance occurs; the threshold behaviour of point interactions for larger couplings was studied in \cite{ALM07,HMK,MAL20}. Hence
\[
W_\pm(n,m)=\delta_{nm}-\frac1{(2\pi)^d}\int_{\T^d}\frac{v\,G_{\omega(\theta)\mp i0}(n)}{1+v\,G_{\omega(\theta)\mp i0}(0)}\,e^{-im\cdot\theta}\,d\theta,
\]
where, by (\ref{eq:kernel}),
\[
G_{E\mp i0}(x)=\mp i\int_0^\infty e^{\mp it(E-d)}\prod_{j=1}^d(\mp i)^{|x_j|}J_{|x_j|}(t)\,dt,
\]
the integral being absolutely convergent.
\end{example}

\section{\texorpdfstring{The dimensions $d=1,2$}{The dimensions d=1,2}}

\begin{proof}[Proof of proposition~\ref{prop:lowdim}]
\emph{Reduction.} Since $V\in\ell_1(\Z^d)$, we have $V(n)\to0$ as $|n|\to\infty$, so the operator $V$ is compact and, in accordance with the Weyl theorem, $\sigma_{ess}(H)=\sigma_{ess}(H_0)=[0,2d]$. Hence the part of $\sigma(H)$ lying below $0$ consists of isolated eigenvalues of finite multiplicity. Therefore, to show that $H$ has an eigenvalue below $0$ it suffices to find $f\in\ell_2(\Z^d)$, $f\ne0$, with $(Hf,f)<0$, since then $\inf\sigma(H)<0$.

\emph{Trial functions.} Recall that for real $f\in\ell_2(\Z^d)$
\begin{equation}\label{eq:form}
(H_0f,f)=\frac12\sum_{\{n,n'\}:\,|n-n'|=1}|f(n)-f(n')|^2,
\end{equation}
where the sum runs over unordered pairs of nearest neighbours. For $R>1$ let
\[
\phi_R(n)=e^{-|n|/R}\quad(d=1),\qquad \phi_R(n)=\max\Big(0,1-\frac{\log\jap n}{\log R}\Big)\quad(d=2).
\]
Then $\phi_R\in\ell_2(\Z^d)$, $0\leq\phi_R\leq1$, and $\phi_R(n)\to1$ for each $n$ as $R\to\infty$. We show that $(H_0\phi_R,\phi_R)\to0$.

For $d=1$, by the mean value theorem $|\phi_R(n+1)-\phi_R(n)|\leq R^{-1}e^{-(|n|-1)/R}$, hence by (\ref{eq:form})
\[
(H_0\phi_R,\phi_R)\leq\frac{e^{2/R}}{2R^2}\sum_{n\in\Z}e^{-2|n|/R}\leq\frac{e^{2/R}}{2R^2}\Big(1+\frac{2}{e^{2/R}-1}\Big)=O(R^{-1}).
\]

For $d=2$, the function $x\mapsto\log\jap x$ satisfies $|\nabla\log\jap x|=|x|/\jap x^2\leq\jap x^{-1}$. If $|n-n'|=1$, every point $x$ of the segment $[n,n']$ satisfies $\jap x\geq\max(1,|n|-1)\geq(1+|n|)/3$. Since $s\mapsto\max(0,s)$ is $1$-Lipschitz, we get
\[
|\phi_R(n)-\phi_R(n')|\leq\frac{3}{(1+|n|)\log R}.
\]
Moreover, $\phi_R(n)=\phi_R(n')=0$ unless $\min(\jap n,\jap{n'})<R$, which implies $|n|\leq R+1$. Each point has four neighbours, so by (\ref{eq:form})
\[
(H_0\phi_R,\phi_R)\leq\frac{18}{\log^2R}\sum_{|n|\leq R+1}\frac{1}{(1+|n|)^2}\leq\frac{C\log(2+R)}{\log^2R}\to0,
\]
because the number of $n\in\Z^2$ with $k\leq|n|<k+1$ is $O(1+k)$.

Finally, $|V(n)\phi_R(n)^2|\leq|V(n)|$ and $V\in\ell_1(\Z^d)$, so by the dominated convergence theorem $(V\phi_R,\phi_R)\to\sum_nV(n)$. Thus
\begin{equation}\label{eq:limform}
\lim_{R\to\infty}(H\phi_R,\phi_R)=\sum_{n}V(n).
\end{equation}

\emph{The case $\sum_nV(n)<0$.} By (\ref{eq:limform}), $(H\phi_R,\phi_R)<0$ for $R$ large, and by the reduction above $H$ has an eigenvalue below $0$.

\emph{The case $\sum_nV(n)=0$.} Since $V\not\equiv0$, there is $a\in\Z^d$ with $V(a)\ne0$. For $\varepsilon\in\R$ put $f=\phi_R+\varepsilon\delta_a$. Since $H$ is a real symmetric operator and $(H\delta_a,\delta_a)=d+V(a)$,
\[
(Hf,f)=(H\phi_R,\phi_R)+2\varepsilon(H\phi_R)(a)+\varepsilon^2\big(d+V(a)\big).
\]
Here $(H\phi_R)(a)=\frac12\sum_{|e|=1}(\phi_R(a)-\phi_R(a+e))+V(a)\phi_R(a)\to V(a)$ as $R\to\infty$. By (\ref{eq:limform}),
\[
\lim_{R\to\infty}(Hf,f)=2\varepsilon V(a)+\varepsilon^2\big(d+V(a)\big).
\]
Choose $\varepsilon=-\eta\sgn V(a)$ with $\eta>0$ so small that $\eta\,|d+V(a)|<2|V(a)|$. Then the limit equals $-2\eta|V(a)|+\eta^2(d+V(a))<0$. Hence $(Hf,f)<0$ for $R$ large, and $f\ne0$; by the reduction above, $H$ has an eigenvalue below $0$.

\emph{Eigenvalues above $2d$.} Let $(Uf)(n)=(-1)^{n_1+\dots+n_d}f(n)$; $U$ is unitary and $U^{-1}=U$. Since $(-1)^{|n+e|_1}=-(-1)^{|n|_1}$ for $|e|=1$, where $|n|_1=n_1+\dots+n_d$, we have
\[
(UH_0U^{-1}f)(n)=d\,f(n)+\frac12\sum_{|e|=1}f(n+e)=\big((2d-H_0)f\big)(n),
\]
and $UVU^{-1}=V$. Hence $UHU^{-1}=2d-(H_0-V)$, so $\lambda$ is an eigenvalue of $H_0-V$ if and only if $2d-\lambda$ is an eigenvalue of $H$. The potential $-V$ belongs to $\ell_1(\Z^d)$ and $-V\not\equiv0$. If $\sum_nV(n)>0$, then $\sum_n(-V(n))<0$, and by the case $\sum_nV(n)<0$ considered above the operator $H_0-V$ has an eigenvalue $\lambda<0$; if $\sum_nV(n)=0$, the same follows from the case $\sum_nV(n)=0$. In both cases $H$ has the eigenvalue $2d-\lambda>2d$.

Combining these cases: if $\sum_nV(n)<0$, $H$ has an eigenvalue below $0$; if $\sum_nV(n)>0$, it has an eigenvalue above $2d$; and if $\sum_nV(n)=0$, it has eigenvalues both below $0$ and above $2d$. In all cases $H$ has an eigenvalue outside $[0,2d]$.

\emph{Absence of decay.} Assume that $\|e^{-itH}\|_{\oneinf}\to0$ as $|t|\to\infty$. For finitely supported $f$ we have
\[
|(e^{-itH}f,f)|\leq\|e^{-itH}f\|_{\ell_\infty}\|f\|_{\ell_1}\leq\|e^{-itH}\|_{\oneinf}\|f\|_{\ell_1}^2\to0.
\]
Let $E$ be an eigenvalue of $H$ and $P$ the orthogonal projection onto the corresponding eigenspace. Since $P\ne0$ and finitely supported sequences are dense in $\ell_2(\Z^d)$, there is a finitely supported $f$ with $Pf\ne0$. The spectral measure $\mu_f$ of $f$ satisfies $\mu_f(\{E\})=\|Pf\|^2>0$ and $\hat\mu_f(t)=\int e^{-it\lambda}d\mu_f(\lambda)=(e^{-itH}f,f)$. By the Wiener theorem
\[
\lim_{T\to\infty}\frac1{2T}\int_{-T}^T|(e^{-itH}f,f)|^2\,dt=\sum_{E'}\mu_f(\{E'\})^2\geq\|Pf\|^4>0,
\]
whereas $(e^{-itH}f,f)\to0$ implies that this limit is zero. This contradiction completes the proof.
\end{proof}

\begin{remark}
The following table summarizes the difference between the dimensions.
\begin{center}
\begin{tabular}{l|c|c}
& $d=1,2$ & $d\geq3$\\ \hline
$\sup_x\int_0^\infty|K_t(x)|\,dt$ & $=\infty$ & $<\infty$ \\
arbitrarily small $V\in\ell_1$, $V\not\equiv0$ & creates bound states & need not \\
$\|e^{-itH}\|_{\oneinf}\to0$ without $P_{ac}(H)$ & never & if $Q(V)<1$
\end{tabular}
\end{center}
For $d=1,2$ dispersive estimates must be stated for $e^{-itH}P_{ac}(H)$ and require a non-perturbative analysis of the resolvent. For $d=1$ this is done in \cite{PelinovskyStefanov,CuccagnaTarulli,EKT}; for $d=2$ the unweighted estimate is, as far as we know, open. The dependence on the dimension of the eigenvalues and threshold resonances created by point potentials on $\Z^d$ was studied in \cite{HMK}.
\end{remark}

\section{Concluding remarks}

We mention some problems which arise naturally from the present work.

1. \emph{Large potentials.} It is natural to expect the estimate $\|e^{-itH}P_{ac}(H)\|_{\oneinf}\leq C\jap t^{-d/3}$ in $d=3$ for decaying potentials without smallness, provided $H$ has no embedded eigenvalues and all the thresholds $0,2,4,6$ are regular points. The interior thresholds $2$ and $4$ have no analogue in $\R^3$, and the threshold analysis developed in \cite{ALMM,ALM07,HMK,MAL20} may be useful here.

2. \emph{$\ell_p$-boundedness of the wave operators.} Is $W_\pm$ bounded in $\ell_p(\Z^d)$, $1<p<\infty$, for the zero-range potential $V=v\delta_0$ with small $|v|$? The explicit formula of section~6 reduces this question to the study of a single oscillatory integral built from the Bessel integrals $G_{E\mp i0}$.

3. \emph{Sharper spatial decay.} The numerical results of appendix~B suggest that $\int_0^\infty|J_a(t)|^3\,dt\leq C(1+|a|)^{-1/2}$. A proof of this inequality would extend part (b) of corollary~\ref{cor:conditions} to $p<6/5$ in $d=3$.

4. \emph{Optimal constants.} Numerically, $L(0)=\int_0^\infty|J_0(t)|^3dt\approx1.230$ seems to be the supremum $L_3$, while the rigorous bound of corollary~\ref{cor:Ld} is $\mathsf C_3\approx2.786$.

\section*{Acknowledgments}
The first author acknowledges support of this research by the Ministry of Education and Science of the Republic of Uzbekistan (Grant No.~FZ-20200929224).

\medskip\noindent\textit{Use of AI tools.} During the preparation of this work the authors used Claude (Anthropic) to assist with drafting and revising the text, checking proofs, searching the literature and performing the numerical checks reported in appendix~B. After using this tool, the authors reviewed and verified all statements, proofs and computations, and take full responsibility for the content of the article.

\section*{Conflict of interest}
The authors have no relevant financial or non-financial interests to disclose.

\section*{Data availability statement}
Data sharing is not applicable to this article, as no datasets were generated or analysed during the current study. The numerical values in appendix~B can be reproduced from the formulas given in the paper.

\appendix
\renewcommand{\thesection}{\Alph{section}}

\section{Estimates for Bessel functions}

\begin{lemma}\label{lem:bessel3}
Let $a\geq1$ be an integer and $x>0$.
\begin{enumerate}[label=(\roman*)]
\item If $x>a$, then $|J_a(x)|\leq(2/\pi)^{1/2}(x^2-a^2)^{-1/4}$.
\item If $x\leq a$, then $|J_a(x)|\leq\exp\big(-\frac23(a-x)^{3/2}a^{-1/2}\big)$.
\end{enumerate}
\end{lemma}

\begin{proof}
(i) Let $x>a$. By the Nicholson formula \cite[(10.9.30)]{DLMF},
\[
J_a^2(x)+Y_a^2(x)=\frac{8}{\pi^2}\int_0^\infty K_0(2x\sinh u)\cosh(2au)\,du,\qquad x>0 .
\]
The change of variable $s=\sinh u$, $du=ds/\sqrt{1+s^2}$, gives
\[
J_a^2(x)+Y_a^2(x)=\frac{8}{\pi^2}\int_0^\infty K_0(2xs)\,\frac{\cosh(2a\operatorname{arsinh}s)}{\sqrt{1+s^2}}\,ds\leq\frac8{\pi^2}\int_0^\infty K_0(2xs)\cosh(2as)\,ds,
\]
since $K_0>0$ on $(0,\infty)$, $0\leq\operatorname{arsinh}s\leq s$ for $s\geq0$, $\cosh$ is increasing on $[0,\infty)$ and $(1+s^2)^{-1/2}\leq1$. We insert the representation $K_0(z)=\int_0^\infty e^{-z\cosh v}\,dv$, $z>0$ \cite[(10.32.9)]{DLMF}. All integrands are non-negative, so by the Tonelli theorem we may integrate first in $s$. For $v\geq0$ put $\alpha=2x\cosh v$ and $\beta=2a$; since $x>a$, we have $\alpha\geq2x>\beta$, and
\[
\int_0^\infty e^{-\alpha s}\cosh(\beta s)\,ds=\frac{\alpha}{\alpha^2-\beta^2}=\frac{x\cosh v}{2(x^2\cosh^2v-a^2)} .
\]
Making the change of variable $y=\sinh v$, $dy=\cosh v\,dv$, $x^2\cosh^2v-a^2=(x^2-a^2)+x^2y^2$, we obtain
\[
\int_0^\infty K_0(2xs)\cosh(2as)\,ds=\frac x2\int_0^\infty\frac{dy}{(x^2-a^2)+x^2y^2}=\frac x2\cdot\frac{\pi}{2x\sqrt{x^2-a^2}}=\frac{\pi}{4\sqrt{x^2-a^2}} .
\]
Since $Y_a^2(x)\geq0$, it follows that
\[
J_a^2(x)\leq\frac{8}{\pi^2}\cdot\frac{\pi}{4\sqrt{x^2-a^2}}=\frac{2}{\pi}\,(x^2-a^2)^{-1/2},
\]
which is (i).

(ii) Let $0<x\leq a$ and put $z=x/a\in(0,1]$. By the Kapteyn inequality \cite[\S8.7]{Watson}, \cite[\S10.14]{DLMF},
\[
|J_a(az)|\leq\frac{z^a\exp\big(a\sqrt{1-z^2}\big)}{\big(1+\sqrt{1-z^2}\big)^a}=e^{aF(z)},\qquad
F(z)=\sqrt{1-z^2}+\log z-\log\big(1+\sqrt{1-z^2}\big).
\]
Clearly $F(1)=0$. Writing $r=\sqrt{1-z^2}$, so that $r'=-z/r$ for $0<z<1$, we have
\[
F'(z)=-\frac zr+\frac1z+\frac{z}{r(1+r)}=\frac1z-\frac{z}{1+r}=\frac{1+r-z^2}{z(1+r)}=\frac{r^2+r}{z(1+r)}=\frac{\sqrt{1-z^2}}{z} .
\]
Hence, for $0<z\leq1$,
\[
-F(z)=\int_z^1F'(u)\,du=\int_z^1\frac{\sqrt{1-u}\,\sqrt{1+u}}{u}\,du\geq\int_z^1\sqrt{1-u}\,du=\frac23(1-z)^{3/2},
\]
where we used $\sqrt{1+u}/u\geq1$ for $0<u\leq1$. Consequently
\[
|J_a(x)|\leq\exp\Big(-\frac23\,a\Big(1-\frac xa\Big)^{3/2}\Big)=\exp\Big(-\frac23\,(a-x)^{3/2}a^{-1/2}\Big),
\]
which is (ii). The proof is complete.
\end{proof}

\begin{proof}[Proof of lemma~\ref{lem:spatial}]
Since $|J_{-a}|=|J_a|$, we may assume $a\geq0$, and for $a=0$ the assertion follows from lemma~\ref{lem:HY}. Let $a\geq1$ be an integer; then $a^{1/3}\leq a$, so that the five ranges below cover $(0,\infty)$. We estimate $I(a)=\int_0^\infty|J_a(t)|^p\,dt$ over these ranges; the constants depend only on $p$.

(1) $0<t\leq a/2$. Here $a-t\geq a/2$, and lemma~\ref{lem:bessel3}(ii) gives $|J_a(t)|\leq\exp\big(-\frac23(a/2)^{3/2}a^{-1/2}\big)=e^{-a/(3\sqrt2)}$. The contribution does not exceed
\[
\frac a2e^{-pa/(3\sqrt2)}\leq c_1a^{-(p-2)/3},\qquad c_1=\sup_{a\geq1}\frac12a^{1+(p-2)/3}e^{-pa/(3\sqrt2)}<\infty.
\]

(2) $a/2\leq t\leq a$. We write $|J_a|^p=|J_a|^{p-1}|J_a|$. By (\ref{eq:landau}), $|J_a(t)|\leq c_Lt^{-1/3}\leq2^{1/3}c_La^{-1/3}$, and by lemma~\ref{lem:bessel3}(ii), $|J_a(t)|\leq\exp\big(-\frac23w^{3/2}a^{-1/2}\big)$ with $w=a-t\in[0,a/2]$. The substitution $w=a^{1/3}y$ gives $w^{3/2}a^{-1/2}=y^{3/2}$ and $dw=a^{1/3}dy$, hence the contribution does not exceed
\[
(2^{1/3}c_L)^{p-1}a^{-(p-1)/3}\int_0^\infty e^{-\frac23w^{3/2}a^{-1/2}}\,dw=(2^{1/3}c_L)^{p-1}\Gamma_0\,a^{-(p-2)/3},
\]
where $\Gamma_0=\int_0^\infty e^{-\frac23y^{3/2}}dy=(\frac32)^{2/3}\Gamma(\frac53)=1.1829\ldots$

(3) $a\leq t\leq a+a^{1/3}$. By (\ref{eq:landau}), $|J_a(t)|^p\leq c_L^pa^{-p/3}$, and the contribution does not exceed $c_L^pa^{-(p-1)/3}\leq c_L^pa^{-(p-2)/3}$.

(4) $a+a^{1/3}\leq t\leq2a$. Here $t^2-a^2=(t-a)(t+a)\geq2a(t-a)$, and lemma~\ref{lem:bessel3}(i) gives $|J_a(t)|^p\leq(2/\pi)^{p/2}(2a)^{-p/4}(t-a)^{-p/4}$. With $w=t-a\in[a^{1/3},a]$ the contribution does not exceed
\[
(2/\pi)^{p/2}(2a)^{-p/4}\int_{a^{1/3}}^aw^{-p/4}\,dw\leq
\begin{cases}
(2/\pi)^{p/2}2^{-p/4}(1-\frac p4)^{-1}a^{1-p/2}, & 3\leq p<4,\\[2pt]
\frac{4}{3\pi^2}\,a^{-1}\log a, & p=4,\\[2pt]
(2/\pi)^{p/2}2^{-p/4}(\frac p4-1)^{-1}a^{-(p-1)/3}, & p>4.
\end{cases}
\]

(5) $t\geq2a$. Here $t^2-a^2\geq\frac34t^2$, and lemma~\ref{lem:bessel3}(i) gives the bound
\[
(2/\pi)^{p/2}(4/3)^{p/4}\int_{2a}^\infty t^{-p/2}\,dt=\frac{(2/\pi)^{p/2}(4/3)^{p/4}}{p/2-1}\,(2a)^{1-p/2}.
\]

It remains to compare the exponents. Since $p\geq3$, we have $\frac p2-1\geq\frac{p-2}{3}$ (this is equivalent to $p\geq2$), $\frac{p-1}{3}>\frac{p-2}{3}$, and $a^{-1}\log a\leq\frac{3}{e}a^{-2/3}$ for $a\geq1$. Hence each of the five contributions is bounded by a constant times $a^{-(p-2)/3}$, and $I(a)\leq C_p'(1+a)^{-(p-2)/3}$ for all $a\geq0$, with $C_p'$ depending only on $p$.

The estimate for $L$ follows from corollary~\ref{cor:Ld} with $p=d$:
\[
L(x)\leq\prod_{j=1}^d\Big(C_d'(1+|x_j|)^{-(d-2)/3}\Big)^{1/d}=C_d'\prod_{j=1}^d(1+|x_j|)^{-\frac{d-2}{3d}}.
\]
Finally, $\sum_{x\in\Z^d}\prod_j(1+|x_j|)^{-r\beta}=\big(\sum_{n\in\Z}(1+|n|)^{-r\beta}\big)^d$ is finite if and only if $r\beta>1$; with $\beta=\frac{d-2}{3d}$ this gives $L\in\ell_r(\Z^d)$ for $r>\frac{3d}{d-2}$. The proof is complete.
\end{proof}

\begin{remark}
The exponent $(p-2)/3$ is not optimal; see appendix~B and \cite[lemma~B.1]{KM}.
\end{remark}

\section{Numerical checks}
The results of this appendix are not used in the proofs. The integrals were computed by the trapezoidal rule with mesh size $0.01$ and truncated at $t=12000$; the omitted tail of $\int_0^\infty|J_0(t)|^3dt$ does not exceed $2(2/\pi)^{3/2}T^{-1/2}\approx0.01$.
\begin{center}
\begin{tabular}{c|cccc}
$d$ & 3 & 4 & 5 & 6\\ \hline
$\int_0^\infty|J_0(t)|^d\,dt$ (numerical) & $1.230$ & $0.908$ & $0.785$ & $0.711$\\
$\mathsf C_d$ (lemma~\ref{lem:HY}) & $2.786$ & $2.401$ & $2.269$ & $2.203$
\end{tabular}
\end{center}
For $p=3$ and $a=10,20,\dots,320$ the integrals $\int_0^\infty|J_a(t)|^3dt$ decrease from $0.191$ to $0.035$, with the fitted decay exponent $\approx-0.49$; for $p=4$ the fitted exponent is $\approx-0.88$. Both are consistent with, and better than, the exponents $-(p-2)/3$ of lemma~\ref{lem:spatial}. The inequalities of lemma~\ref{lem:bessel3} were also checked numerically for $1\leq a\leq3000$.

\end{document}